\documentclass{amsart}
\usepackage{amsfonts}

\newtheorem{theorem}{Theorem}
\theoremstyle{plain}

\newtheorem{corollary}{Corollary}

\newtheorem{example}{Example}

\newtheorem{lemma}{Lemma}

\newtheorem{proposition}{Proposition}

\numberwithin{equation}{section}
\newcommand{\func}[1]{\operatorname{#1}}

\begin{document}
\title[Exactness defects in equivariant $KKO$-theory]{On Exactness Defects
in Quotient-Stage Equivariant $KKO$-Theory for Towers of Real $G$-$C^*$%
-Algebras}
\author{Alexander A. Katz}
\address{Dr. Alexander A. Katz, Department of Mathematics and Computer
Science, St. John's College of Liberal Arts and Sciences, St. John's
University, 8000 Utopia Parkway, SJH-334-G, Queens, NY 11439, USA}
\email{katza@stjohns.edu}
\date{December 25, 2026}

\begin{abstract}
For a second-countable compact group, we construct an extension of towers of
real equivariant $C^*$-algebras and compute the obstruction to choosing
compatible lifts of Kasparov classes. All bonding maps are surjective, and
the equivariant completely positive contractive sections commute with them.
The construction uses nonzero finite-dimensional real representations. For
every source tower and every degree, the obstruction group is the cokernel
of completion with respect to the successive products of these
representations. For the group of order two, representations of the same
dimension can yield nonisomorphic obstruction modules. For a tower of finite
products of real scalars, we compute the kernel of restriction to finite
summands and prove that the restriction sequence does not split. For finite
groups, the homology of the real--complex comparison sequence is annihilated
by two. For the trivial group, every constant odd multiplicity greater than
one attains the bound.
\end{abstract}

\maketitle

\setlength{\emergencystretch}{2em}

\lefthyphenmin=2\righthyphenmin=3

\enlargethispage{2pt}

\section{Introduction}

For each $j\geq1$, the congruence $3a\equiv-1\pmod{2^j}$ has a unique
solution modulo $2^j$. These solutions agree under reduction, yet no integer
solves all the congruences at once. We shall encounter exactly this problem
when we try to lift a compatible family of Kasparov classes through a tower
of extensions. Each class lifts. Can we choose the lifts to agree under the
bonding maps?

Throughout, $G$ is compact and second countable. We work with sequences $%
A=(A_i)$ and $B=(B_j)$ of separable real $G$-$C^*$-algebras, with arrows
from later stages onto earlier ones. Our groups are 
\begin{equation}  \label{formula}
P_n(A,B)=\varprojlim _j\varinjlim _i{\func{KKO}}^G_n(A_i,B_j).
\end{equation}
At each target stage $j$ a class comes from a single source stage $i$, but $i
$ may depend on $j$. This is the usual morphism formula for pro-objects in
the Kasparov category. For a stagewise semisplit extension, the filtered
colimit preserves exactness, so a class with zero boundary lifts at each
target stage. The difficulty is that two successive lifts may disagree after
passage to the earlier stage. Their difference lies in the kernel of the map
induced by the quotient. Can we correct all these differences at once? The
obstruction belongs to the first derived limit of these kernels (Section~\ref%
{obstruction}). Compatible completely positive contractive sections do not
settle the question, since they need not be $*$-homomorphisms. This loss of
exactness occurs in \eqref{formula} and implies no failure of excision for
an intrinsic theory of the inverse limits.

Choose nonzero finite-dimensional orthogonal $G$-representations $V_j$ and
set $w_j=[V_1]\cdots[V_j]$ in the real representation ring $RO(G)$. With $U$
a complete separable real $G$-universe and $D={\mathcal{K}}(U)$, put 
\begin{equation*}
H=\varinjlim_i\func{KKO}_n^G(A_i,SD),\qquad  \widehat H_w=\varprojlim_j
H/w_jH. 
\end{equation*}
Theorem~\ref{realization} gives a single extension $J\to E\to Q$ for all
source towers $A$ and all degrees $n$. In the sequence 
\begin{equation*}
P_n(A,E)\longrightarrow P_n(A,Q)\xrightarrow{\partial}P_{n-1}(A,J), 
\end{equation*}
we identify $P_n(A,E)$ with $H$ and $\ker\partial$ with $\widehat H_w$.
Under these identifications the first map, with codomain restricted to $%
\ker\partial$, sends $h$ to its residues modulo $w_jH$. The defect at $%
P_n(A,Q)$ is therefore the cokernel of the completion map. Neither
injectivity of multiplication by $w_j$ nor separation of the filtration is
needed. Mapping cones prescribe the subgroups $w_jH$. Mapping cylinders then
realize them as kernels of maps induced by quotient homomorphisms. Finally,
a mapping-path construction makes the bonding maps surjective in all three
towers without changing the induced diagram of groups.

For the group of order two, the regular representation and the sum of two
trivial representations have the same dimension, but their defects are not
isomorphic as representation-ring modules. Even for the trivial group,
restriction to every finite summand of the source can miss a continuum of
classes. A family of coordinate classes of order three may admit only lifts
of infinite order, so the restriction map has no additive section
(Proposition~\ref{torsion}).

A related lifting problem arises in the real--complex comparison sequence.
We exhibit nonzero homology of order two. This is distinct from the failure
of complexification to be injective or surjective onto fixed points: both
can already occur in an exact sequence.

\subsection*{Relation to inverse-limit theories}

The topological setting of projective limits is discussed by Fragoulopoulou 
\cite{Fragoulopoulou} and, for real algebras, by Katz and Friedman \cite%
{KatzFriedman}. Forming groups before taking limits is different from
constructing a theory on the limit algebra. For example, Phillips \cite[%
Theorem 3.2]{Phillips} obtains for representable $K$-theory of a surjective
sequence of $\sigma$-$C^*$-algebras a Milnor sequence with kernel ${%
\varprojlim{}^1}_j RK_{n+1}(B_j)$ and quotient $\varprojlim _j RK_n(B_j)$.
Our construction retains only ordinary compatible families on the target
side.

Weidner constructs groups from coherent data and develops the product in
Part I \cite{WI}; Part II \cite{WII} treats Puppe sequences and limit
formulas. The distinction between coherence and compatibility of classes is
important here: equality after passing to a later quotient supplies neither
a specified homotopy nor compatibility among homotopies.

Schochet \cite{Schochet} allows both ground fields. In Theorem 7.1 he
assumes compact $G$ and either cofibrations as connecting maps or a
separable nuclear $\sigma$-$G$-$C^*$-algebra as limit. Part (1) gives a
Milnor sequence with a separable ordinary $G$-$C^*$-algebra as source. Part
(2), with separable stages, gives source continuity for an ordinary $G$-$C^*$%
-algebra as target. In particular, replacing the fixed source of part (1) by
a general inverse limit is not justified by part (2).

Bonkat \cite[S\"atze 4.5.4 and 4.5.5]{Bonkat} works with systems in his
category, with quotient connecting maps and nuclear component algebras in
the varying sequence. The first statement is a target Milnor sequence with a
system as source; the second is a source direct-limit formula with a single
algebra as target. In the complex setting Barnea, Joachim and Mahanta \cite[%
Theorems 5.4--5.7 and 5.9]{BJM} state the nuclear surjective sequence
versions, prove continuity results for their own theory under weaker
hypotheses, and compare the two theories for pairs of nuclear separable
surjective sequences. In that comparison range, applying source continuity
to each ordinary target in the right-hand term of the Milnor sequence gives
a limit of colimits. This observation concerns the right-hand term, not the
middle group. Our derived limit below measures failure to lift a family
along a map of towers; it is not asserted to be the kernel of a comparison
from any of these theories. We work only with strict towers.

\subsection*{Completion and the realization problem}

The algebraic calculation for powers of a prime is classical: see \cite[%
Example 3.5.5]{Weibel}. For a different completion problem, Arano and Kubota 
\cite[Theorems 3.15 and 3.21]{AK} study complex equivariant $KK$-theory for
a compact Lie group and a family of subgroups. Under their finite generation
hypotheses in both degrees, they compare the categorical filtration with the
one coming from products of restriction ideals in the complex representation
ring. They identify the completion with, in particular, the corresponding
equivariant $RKK$-group over the classifying space for the family. For the
family consisting of the trivial subgroup, the restriction ideal is the
augmentation ideal.

Here the distinction already appears on coefficients. Every element of a
subgroup restriction ideal has dimension zero, whereas each $w_j$ has
strictly positive dimension. In Example~\ref{sign} the two kinds of
filtration on the same integral lattice give isomorphic additive defects but
different actions of the sign representation. Our aim is to realize the
cokernel of a prescribed completion map by an extension of towers. We impose
no finite generation condition on $H$, and make no identification with a
classifying space or a derived completion. Even the scalar factors, which
need no equivariant completion theorem, require care: an amplification on
compact operators is usually not onto, whereas our quotient stages must be
joined by surjections.

\section{Preliminaries}

A real $C^*$-algebra is a norm-closed real self-adjoint operator algebra on
a real Hilbert space, up to isometric $*$-isomorphism. The action of $G$ is
by real $*$-automorphisms and is point-norm continuous. Morphisms are
equivariant $*$-homomorphisms, not necessarily unital. All stage algebras
are separable and trivially graded unless a grading is specified. We use
spatial tensor products and the diagonal action; intervals and Clifford
generators have trivial action. Put $SD=C_0((0,1),D)$.

The topological inverse limit of a tower consists of compatible families in
the unrestricted product, with seminorms $p_i(a)=\|a_i\|$. It is complete as
a closed subspace of a product of Banach spaces. Each projection is onto:
starting with a prescribed coordinate, lift recursively to later coordinates
and project to earlier ones. Thus the normed quotient by $\ker p_i$ is
precisely $A_i$. The action is continuous since continuity can be tested in
every coordinate. In particular, no uniform bound on the norms of all
coordinates enters the term ``quotient stage.''

\subsection*{Finite-stage input}

For graded modules we follow the sign conventions of \cite[Sections
14.1--14.4]{Blackadar}, over the real field here: interchanging homogeneous
factors of degrees $p,q$ contributes $(-1)^{pq}$. For the real theory see
also \cite[Sections 2.3--2.5]{Schroeder}. We use real Kasparov theory \cite%
{K80,Kasparov,Schochet}. For clarity, the degree-zero cycles have a
countably generated graded real Hilbert $D$-module $E$ with continuous
grading-preserving action satisfying 
\begin{equation*}
g(\xi d)=(g\xi)(gd),\qquad  \langle
g\xi,g\zeta\rangle=g\langle\xi,\zeta\rangle, 
\end{equation*}
a graded equivariant representation $\phi:C\to{\mathcal{L}}_D(E)$, and an
odd adjointable operator $F$ with norm-continuous orbit. For homogeneous $a$
the operators 
\begin{equation*}
[F,\phi(a)]_{\mathrm{gr}},\quad (F-F^*)\phi(a),\quad  (F^2-1)\phi(a),\quad
(gF-F)\phi(a) 
\end{equation*}
are compact, that is, in the closed span of the maps $\xi\mapsto u\langle
v,\xi\rangle$. Here $gF$ denotes conjugation by the module action. Homotopy
uses $C([0,1],D)$ with endpoint evaluation, and addition is direct sum.

We use homological indices. Set 
\begin{equation*}
{\func{KKO}}_n^G(C,D)={\func{KKO}}^G(C,S^nD)\qquad(n\geq0) 
\end{equation*}
and extend by real Bott periodicity of period eight. In particular ${\func{%
KKO}}_n({\mathbb{R}},D)=KO_n(D)$ for trivial $G$. Complex indices have
period two. Products use the ordered suspension coordinates (suspend the
second class by the degree of the first), with the usual Bott
identifications. We use the finite-stage associative product, its
naturality, homotopy and Morita invariance, and the natural long exact
sequence for equivariantly semisplit extensions. In the latter the boundary
lowers the index by one. Semisplit means that the quotient has an
equivariant completely positive contractive real-linear section, abbreviated
c.p.c.; complete positivity is tested at every real matrix level. Indeed, in 
\cite[Definition 5.2 and Theorem 5.7(1)]{Schochet} the group must be
compact, the extension positively split, and both the middle algebra and the
fixed first argument separable. At an ordinary stage all elements are
bounded, the section is graded for trivial gradings, and contractivity is
precisely the required norm estimate. The same applies after suspension,
with the section acting pointwise. The cone sequence gives the shifts, with
the connecting map out of $F_n(Q)$ landing in $F_{n-1}(J)$ for a covariant
homological functor $F$. We use no exactness theorem for extensions of
topological inverse limits.

\section{Products and strict morphisms}

Write $a_{ii^{\prime }}:A_{i^{\prime }}\to A_i$ for the bonding maps, $i\leq
i^{\prime }$, including identities, and similarly for other towers. A strict
morphism $f:A\to B$ is a sequence $f_i:A_i\to B_i$ satisfying $b_{ii^{\prime
}}f_{i^{\prime }}=f_i a_{ii^{\prime }}$. These form a category ${\mathsf{T}}%
_G$ under levelwise composition. A single algebra also denotes the constant
tower. Write 
\begin{equation*}
F_n^A(D)=\varinjlim _i{\func{KKO}}_n^G(A_i,D). 
\end{equation*}
The maps in this colimit are $a_{ii^{\prime }}^*$; in $P_n(A,B)=\varprojlim
_j F_n^A(B_j)$ the maps are $(b_{jj^{\prime }})_*$. Thus a strict $A^{\prime
}\to A$ acts by pullback and $B\to B^{\prime }$ by pushforward.

\begin{proposition}
\label{product} The groups $P_*$ give a graded additive category on the
objects of ${\mathsf{T}}_G$. Strict morphisms map functorially to degree
zero. Passing to any cofinal subsequence in either variable gives canonical
isomorphisms compatible with composition.
\end{proposition}

\begin{proof}
Take $x\in P_r(A,B)$ and $y\in P_s(B,C)$. Represent $y_k$ by $v\in{\func{KKO}%
}_s^G(B_j,C_k)$ and then $x_j$ by $u\in{\func{KKO}}_r^G(A_i,B_j)$. Define $%
(x\otimes_B y)_k$ to be the colimit class of $u\otimes_{B_j}v$. Equality of
two choices of $u$ holds after pullback to a later source, where the
products agree by naturality.

For $j^{\prime }\geq j$ take a representative $u^{\prime }$ of $x_{j^{\prime
}}$. After a common source pullback we have $u=(b_{jj^{\prime }})_*u^{\prime
}$. With $b=b_{jj^{\prime }}$, associativity with the homomorphism class
gives 
\begin{equation*}
(b_*u^{\prime })\otimes_{B_j}v=u^{\prime }\otimes_{B_{j^{\prime }}}(b^*v). 
\end{equation*}
Thus it is the later class that is pushed forward and the earlier one that
is pulled back. Two choices of $v$ become equal on some such refinement.
Pushing a representative at $k^{\prime }$ down to $k$ verifies compatibility
in the last variable. Common refinements for sums give bilinearity. For
three factors start with the last representative and work backward to choose
the preceding two. These same three representatives compute either
parenthesization by the independence just proved, so finite-stage
associativity applies.

At coordinate $j$ take the class of $1_{B_j}={\mathrm{id}}_{B_j}$ in the
colimit. These classes are compatible since both comparisons at $j^{\prime }$
give $[b_{jj^{\prime }}]$. They act on the right by using the identity at
the output stage and on the left by using the identity at the source stage
of the chosen representative. The same argument with $[f_i]$ gives the
asserted functor and recovers both variance maps by composition. The zero
tower is a zero object. On the levelwise direct sum the inclusions $e_t$ and
projections $p_t$ satisfy $p_t e_u=\delta_{tu}1$ and $\sum e_t p_t=1$ in
degree zero by finite-stage additivity (here juxtaposition is ordinary
composition). Hence it is a biproduct.

Every source representative pulls back to a subsequence stage, and every
witnessed equality persists at a later subsequence stage. A compatible
target family on a subsequence extends uniquely by projection from any later
retained stage. These inverse identifications respect products by the
displayed balance identity.
\end{proof}

\subsection*{When one tower is constant}

Write $|B|$ for the topological limit and $\mathcal{S}_n^G$ for Schochet's
intrinsic groups over the real field, indexed so that suspension of the
target increases the index. More precisely we evaluate degree zero on $%
(X,S^nY)$ for $0\le n<8$, using the trivial real suspension directions. In
the Clifford convention of \cite[Section 3, Theorem 3.9]{Schochet}, a source
Clifford factor for a trivial oriented line corresponds by Bott equivalence
to one target suspension: the suspension tensored with that Clifford factor
is equivalent to the unit. Thus the neighboring term of the telescope
sequence uses $S^{n+1}Y$, not $S^{n-1}Y$. On ordinary separable algebras
these are the usual Kasparov groups. In the next two statements the
hypothesis on a tower $T$ is the following alternative:

\begin{enumerate}
\item every bonding map is a cofibration in the sense of \cite[Theorems 4.9
and 7.1]{Schochet}; or

\item $|T|$ is a separable nuclear $\sigma$-$G$-$C^*$-algebra.
\end{enumerate}

In particular, surjectivity is not being used as a substitute for the
cofibration hypothesis.

\begin{corollary}
\label{constantfirst} Suppose $B$ satisfies this alternative and $D$ is an
ordinary separable real $G$-$C^*$-algebra. There is a natural exact sequence 
\begin{equation*}
0\to{\varprojlim{}^1}_j{\func{KKO}}_{n+1}^G(D,B_j)\to  \mathcal{S}%
_n^G(D,|B|)\to P_n(D,B)\to0. 
\end{equation*}
Thus the right-hand map is an isomorphism if the indicated degree-$n+1$
tower is Mittag--Leffler.
\end{corollary}

\begin{proof}
Apply \cite[Theorem 7.1(1)]{Schochet} with compact $G$ and fixed separable
source. The map to the inverse limit is induced by the projections. At every 
$j$ the source colimit is constant with value ${\func{KKO}}_n^G(D,B_j)$,
identifying the last term. The vanishing criterion follows from the
computation of ${\varprojlim{}^1}$ below.
\end{proof}

\begin{corollary}
Suppose $A$ satisfies the alternative above. For an ordinary separable real $%
G$-$C^*$-algebra $D$, pullback along the projections induces an isomorphism 
\begin{equation*}
P_n(A,D)\longrightarrow \mathcal{S}_n^G(|A|,D). 
\end{equation*}
\end{corollary}

\begin{proof}
The target limit is constant, leaving $\varinjlim _i{\func{KKO}}_n^G(A_i,D)$%
. All $A_i$ are separable, so \cite[Theorem 7.1(2)]{Schochet} identifies
this colimit by the asserted map. Part (2) allows any ordinary $G$-$C^*$%
-algebra as target; the separability restriction here keeps $D$ in our
category. The argument does not apply with an arbitrary $|B|$ in place of $D$%
.
\end{proof}

\section{The obstruction to compatible lifts}

\label{obstruction} For a tower $L$ of abelian groups with maps $t_j$ put 
\begin{equation*}
d_L:\prod L_j\to\prod L_j,\qquad (d_L z)_j=z_j-t_jz_{j+1}. 
\end{equation*}
Its kernel is $\varprojlim L_j$ and its cokernel is the countable derived
limit ${\varprojlim{}^1} L_j$. A tower is Mittag--Leffler if the images from
later stages eventually stabilize at each fixed stage. See \cite[Definition
3.5.1, Corollary 3.5.4 and Proposition 3.5.7]{Weibel}. We recall the
standard derived-limit argument to fix the sign of the obstruction class
used below.

\begin{theorem}
\label{defect} Let $U_j\xrightarrow{f_j}V_j\xrightarrow{g_j}W_j$ be
compatible and exact at $V_j$. Write $K_j=\ker f_j$. Then naturally 
\begin{equation}  \label{kernel}
\frac{\ker(\varprojlim g_j)}{{\func{im}}(\varprojlim f_j)} \cong\ker\big({%
\varprojlim{}^1} K_j\longrightarrow{\varprojlim{}^1} U_j\big).
\end{equation}
If $K$ is Mittag--Leffler the defect vanishes. If $U$ is Mittag--Leffler the
defect is all of ${\varprojlim{}^1} K_j$.
\end{theorem}

\begin{proof}
A compatible $v$ killed by $g$ has lifts $u_j$ in $U_j$. Then $d_Uu$ belongs
to $\prod K_j$, and changing lifts adds an element of ${\func{im}} d_K$. The
resulting class vanishes precisely when subtracting an element of $\prod K_j$
gives compatible lifts. Conversely, any element of $\prod K_j$ that equals $%
d_Uu$ yields the compatible family $(f_ju_j)$, proving \eqref{kernel}. This
description also proves naturality.

For a Mittag--Leffler tower $L$ let $I_j$ be the stable images. The maps $%
I_{j+1}\to I_j$ are onto by taking a stage beyond both stabilization
indices. Thus $d_I$ is onto by recursive lifting. In $N=L/I$ all
sufficiently long composites into each fixed coordinate are zero. For $%
b\in\prod N_j$, the finite-at-each-coordinate sum $z_j=\sum_{k\ge j}t_{jk}b_k
$, with $t_{jk}$ the composite and $t_{jj}=1$, solves $d_Nz=b$. First solve
modulo $I$, lift coordinatewise and then correct the error in $I$. This
proves surjectivity of $d_L$.
\end{proof}

For a strict extension $J\to E\to Q$ exact and semisplit at every stage,
apply $F_*^A$ to the ordinary long sequences. The resulting rows remain
exact: a representative killed in a filtered colimit is killed at some later
source stage, where it has a preimage. Naturality makes these rows a tower.
At each position apply Theorem~\ref{defect} with $f$ the incoming map. Thus
the sufficient Mittag--Leffler tests are on kernels \emph{after} the source
colimit, not separately for each $A_i$. In particular surjectivity of the
algebra bonding maps alone supplies no such test.

\section{Realizing completion defects}

\label{construction} The maps that realize the prescribed filtration need
not be surjective. We therefore allow arbitrary bonding maps at first and
replace the three towers together. Replacing them separately would leave us
with the problem of making the sections commute with the new bonding maps.

\begin{lemma}
\label{paths} Let $0\to I_j\to D_j\xrightarrow{p_j}B_j\to0$ be a sequence of
extensions with commuting connecting maps. Suppose there are equivariant
c.p.c. sections $s_j$ commuting with these maps. There is a sequence of
extensions with the same properties and surjective connecting maps in all
three columns, together with a map from the original sequence which is an
equivariant homotopy equivalence at each position.
\end{lemma}

\begin{proof}
For an arrow $h:X\to Y$ put 
\begin{equation*}
M(h)=\{(x,\gamma)\in X\oplus C([0,1],Y):\gamma(0)=h(x)\}. 
\end{equation*}
Evaluation at one is onto by using $(0,t\mapsto ty)$. The inclusion $%
e_h(x)=(x,\func{const}_{h(x)})$ is a homotopy equivalence with inverse
projection onto $X$: replace $\gamma(t)$ by $\gamma(ut)$ as $u$ runs from
one to zero. These operations commute with maps of arrows.

Start with the original first row and identity inclusions. Given the
replaced row at $j$ and its inclusions $e_j^X$, for each column $X$ take as
row $j+1$ the algebra $M(h_X)$ where $h_X$ is the original bonding map
followed by $e_j^X$. Use evaluation at one as bonding map and $e_{h_X}$ as
new inclusion. Their composite is $h_X$, so the inclusions form a map of
sequences. The induced quotient on pairs applies the old quotient at stage $%
j+1$ to the first entry and the replaced quotient at $j$ pointwise to the
path. Its kernel is exactly $M(h_I)$. A section is 
\begin{equation*}
(b,\gamma)\longmapsto(s_{j+1}b,\widetilde s_j\circ\gamma), 
\end{equation*}
where $\widetilde s_j$ is the previously constructed section. The
initial-value condition follows from commutation of the original sections
and preservation of sections by the inclusions, which the formula itself
perpetuates. The section is equivariant and c.p.c. coordinatewise, commutes
with evaluation at one, and proves surjectivity of the quotient. All
algebras remain separable as closed subalgebras of separable metric
algebras, and the path actions are continuous by compactness of the interval.

For clarity, in each column the inductive step is the commutative diagram 
\begin{equation*}
\begin{array}{ccc}
X_{j+1} & \xrightarrow{e_{h_X}} & M(h_X)=\widetilde X_{j+1} \\ 
{\scriptstyle t_j^X}\downarrow &  & \downarrow{\scriptstyle \mathrm{ev}_1}
\\ 
X_j & \xrightarrow{e_j^X} & \widetilde X_j .%
\end{array}
\end{equation*}
Here $t_j^X$ is the original arrow. The horizontal homotopy inverses need
not form a map of towers. After applying a homotopy invariant functor the
horizontal arrows are isomorphisms, so their inverses then commute with the
vertical maps.
\end{proof}

\subsection*{Representations as multiplicities}

Write $R=RO(G)$ for the Grothendieck ring of finite-dimensional continuous
real orthogonal representations, with direct sum and tensor product.
Tensoring a cycle with a representation in even degree gives the $R$-action;
this commutes with source pullback, target pushforward and suspension. The
tensor flip identifies the two orders of tensoring. Direct sums give
addition, and the trivial line acts as the identity. In particular the
action passes to $F_*^A$ and $P_*$.

\begin{lemma}
\label{amplify} There is a separable orthogonal $G$-space $U$ such that for
each nonzero finite-dimensional orthogonal representation $V$ there is an
equivariant orthogonal isomorphism $u_V:U\otimes V\to U$. On $D={\mathcal{K}}%
(U)$ with the conjugation action, the endomorphism 
\begin{equation*}
\lambda_V(T)=u_V(T\otimes 1_V)u_V^* 
\end{equation*}
acts by $[V]$ on $F_n^A(D)$ and $F_n^A(SD)$ for every $A,n$.
\end{lemma}

\begin{proof}
Since $G$ is compact and second countable, $L^2(G)$ is separable. By the
Peter--Weyl theorem \cite[Theorem 5.12, p.~143]{Folland}, inequivalent
complex irreducible representations give mutually orthogonal nonzero
coefficient spaces in $L^2(G)$. There are therefore only countably many
complex irreducible types. If $W$ is a finite-dimensional irreducible real
representation, projection of its complexification onto an irreducible
summand restricts to a nonzero real intertwiner on $W$, since $W$ spans its
complexification over ${\mathbb{C}}$. This intertwiner is injective by
irreducibility. Each complex irreducible, viewed over the reals, has only
finitely many irreducible constituents. Thus the real types are countable as
well. Form $U$ by taking countably many copies of each type in a Hilbert
direct sum. The direct sum is strongly continuous by approximation on finite
sums. For each irreducible $W$, the representation $W\otimes V^*$ occurs
infinitely often in $U$ on mutually orthogonal summands. Since $V^*\otimes V$
contains the invariant identity line, $W$ occurs infinitely often in $%
U\otimes V$. Conversely the latter is separable and decomposes into finite
irreducibles by decomposing each tensor summand. Matching the multiplicities
gives $u_V$.

Conjugation is norm continuous on each rank-one operator by continuity on
its two vectors and hence on all compacts by approximation. Finite
dimensionality of $V$ makes $T\otimes 1_V$ compact. The formula is therefore
an equivariant $*$-homomorphism into $D$. The $D$--${\mathbb{R}}$
imprimitivity module $U$ has left inner product $\theta_{x,y}$ and right
inner product the real scalar product. Both are full and equivariant. Its
class $[U]$ is invertible, with inverse the dual module: the two contraction
maps identify the balanced products with $D$ and ${\mathbb{R}}$,
respectively. In the product 
\begin{equation*}
[\lambda_V]\otimes_D[U]=[U]\otimes_{\mathbb{R}}[V] 
\end{equation*}
the left side is $U$ with left action through $\lambda_V$ (the
representation is nondegenerate). The isometry $u_V^*$ intertwines it with
the right side, with left action $T\otimes 1_V$. These are compact left
actions with zero cycle operator. Right multiplication by $[U]$ intertwines
the $R$-actions by the associativity and flip maps on tensors. Canceling
this equivalence proves the assertion at every stage, hence also after
suspension and passage to the colimit.
\end{proof}

Changing $u_V$ to $u^{\prime }_V$ conjugates $\lambda_V$ by the equivariant
orthogonal operator $u^{\prime }_Vu_V^*$ in the multiplier algebra of $D$.
Left multiplication by this operator intertwines the two homomorphism cycles
on $D$. Thus the induced class is independent of the identification,
although the homomorphisms used in the construction need not be equal.

\begin{theorem}
\label{realization} Let $V_1,V_2,\ldots$ be nonzero finite-dimensional
orthogonal representations of $G$, and put $w_j=\prod_{a=1}^j[V_a]$. There
is a strict extension 
\begin{equation*}
0\longrightarrow J\longrightarrow E\xrightarrow{p}Q\longrightarrow0 
\end{equation*}
of towers with compatible equivariant c.p.c. sections such that for every $%
A,n$, with $D$ as in Lemma~\ref{amplify} and $H=F_n^A(SD)$, one has natural $%
R$-module identifications 
\begin{align*}
P_n(A,E)&\cong H, \\
\ker\big(P_n(A,Q)\xrightarrow{\partial}P_{n-1}(A,J)\big) &\cong\widehat
H_w=\varprojlim_j H/w_jH.
\end{align*}
The map $p_*$ into this kernel is simultaneous reduction. In particular,
with $\mathcal{D}_w(H)$ denoting the defect at $P_n(A,Q)$, there is an exact
sequence 
\begin{equation}  \label{completion}
0\to\bigcap_j w_jH\to H\to\widehat H_w\to\mathcal{D}_w(H)\to0, \qquad 
\mathcal{D}_w(H)\cong{\varprojlim{}^1}_j w_jH,
\end{equation}
where the last tower uses inclusions of images.
\end{theorem}

\begin{proof}
Choose the maps of Lemma~\ref{amplify} and set 
\begin{equation*}
\alpha_1=\lambda_{V_1},\qquad  \alpha_{j+1}=\alpha_j\circ\lambda_{V_{j+1}}. 
\end{equation*}
No compatibility of the isometries under tensor products is assumed. This
recursion supplies literal equalities of homomorphisms, and $\alpha_j$ acts
by $w_j$. The distinction matters when constructing the next maps of
algebras.

Form the cones 
\begin{equation*}
B_j=\{(d,f)\in D\oplus C_0([0,1),D): f(0)=\alpha_j(d)\}  
\end{equation*}
with inclusions 
\begin{equation*}
i_j:SD\to B_j,\qquad f\mapsto(0,f). 
\end{equation*}
The maps $b_j(d,f)=(\lambda_{V_{j+1}}d,f)$ take $B_{j+1}$ to $B_j$ and
satisfy $b_ji_{j+1}=i_j$. The cone extension by $SD$ with quotient $D$ has
section $d\mapsto(d,(1-t)\alpha_j(d))$, with the second entry viewed as a
function of $t$. It is the pullback along $\alpha_j$ of the path extension
with quotient evaluation at zero. For that path extension the middle algebra
is contractible (translate the variable toward one, extending by zero at
one). Thus its boundary $F_{n+1}^A(D)\to F_n^A(SD)$ is an isomorphism. By
naturality the cone boundary is the composite of $(\alpha_j)_*$ with this
isomorphism. Exactness gives 
\begin{equation}  \label{mult}
\ker\big((i_j)_*:H\longrightarrow F_n^A(B_j)\big)=w_jH.
\end{equation}
This argument needs only the image of the boundary and is independent of its
sign.

Now use the mapping cylinders of the inclusions, rather than the cone
extensions themselves. Put $D_j^{\prime }=M(i_j)$ and $p_j^{\prime }=\mathrm{%
ev}_1:D_j^{\prime }\to B_j$. The connecting map on $D_j^{\prime }$ is the
identity on $SD$ and applies $b_j$ pointwise on paths. It preserves $%
I_j^{\prime }=\ker p_j^{\prime }$. The sections $b\mapsto(0,t\mapsto tb)$
are c.p.c. and commute with these maps. Via $e_{i_j}$, the middle group
identifies with $H$, its bonding map with the identity, and the quotient map
with $(i_j)_*$. Lemma~\ref{paths} applied to these three columns gives the
required towers $J,E,Q$. Its maps preserve the group diagrams, including the
boundaries, by homotopy invariance and naturality.

The middle column is therefore constant on groups. By \eqref{mult} the stage
images in the quotient column are $H/w_jH$ with reduction maps, since $%
b_ji_{j+1}=i_j$. These images are precisely the boundary kernels. Taking
compatible families commutes with taking kernels, giving both
identifications. Theorem~\ref{defect} applied to the constant middle column
now identifies the cokernel with ${\varprojlim{}^1}_j w_jH$.
\end{proof}

The path boundary used above commutes with $R$: tensoring by a finite
representation commutes with the cone maps and the suspension
identification. In particular it carries $w_jF_{n+1}^A(D)$ onto $w_jH$.
Neither the sign convention for this identification nor a choice of
generators of a kernel enters \eqref{completion}.

\section{Integral computations of the defect}

For a divisibility chain $m_j\mid m_{j+1}$ of positive integers take $V_1$
trivial of dimension $m_1$ and $V_{j+1}$ trivial of dimension $m_{j+1}/m_j$.
Then $w_j=m_j$; we use this specialization in the next two corollaries.

\begin{corollary}
\label{adic} For $G$ trivial and $m_j=2^j$, the extension of Theorem~\ref%
{realization} fails to be exact on applying $P_7({\mathbb{R}},-)$ at the
quotient, with defect ${\mathbb{Z}}_2/{\mathbb{Z}}$, where ${\mathbb{Z}}_2$
denotes the $2$-adic integers.
\end{corollary}

\begin{proof}
Stability and Bott periodicity give $KO_7(SD)=KO_8(D)={\mathbb{Z}}$. The
kernel in the theorem is ${\mathbb{Z}}_2$ and the image is the diagonal copy
of ${\mathbb{Z}}$. For an explicit family take the residues of $\sum_{2k<j,\
k\ge0}2^{2k}$ modulo $2^j$. Multiplying by three gives $-1$ modulo $2^j$ for
every $j$. An integral lift $a$ would satisfy $3a+1\in\bigcap_j2^j{\mathbb{Z}%
}=0$, an impossibility. Arbitrary binary digit sequences give distinct
elements of ${\mathbb{Z}}_2$, so the quotient by the countable image is
uncountable.
\end{proof}

\begin{corollary}
Let $m_1\mid m_2\mid\cdots$ be positive integers. In Theorem~\ref%
{realization} take the trivial representations of dimensions $%
m_1,m_2/m_1,m_3/m_2,\ldots$. Suppose that $H$ is finitely generated as an
abelian group and has rank $d$. Then there is a noncanonical isomorphism of
abelian groups 
\begin{equation*}
\mathcal{D}_w(H)\cong\left((\varprojlim _j{\mathbb{Z}}/m_j{\mathbb{Z}})/{%
\func{im}}{\mathbb{Z}}\right)^d. 
\end{equation*}
The defect vanishes precisely when $d=0$ or the sequence $(m_j)$ is bounded.
Otherwise it has cardinality continuum.
\end{corollary}

\begin{proof}
Choose a decomposition $H\cong{\mathbb{Z}}^d\oplus T$ with $T$ finite. This
decomposition need not respect the $RO(G)$-action. It does respect
multiplication by each integer $m_j$. Hence the completion map splits into
the maps on the indicated summands. Since $m_jT$ eventually stabilizes,
every compatible family of residues in $T/m_jT$ comes from $T$. Only the $d$
infinite cyclic summands contribute to the cokernel.

A bounded divisibility chain likewise stabilizes. If the chain is unbounded,
pass to a strictly increasing cofinal subsequence. Each residue then has at
least two distinct lifts at the next stage. Choosing two at every vertex
embeds the infinite binary sequences in the limit, which itself lies in a
countable product of finite sets. Quotienting by a countable subgroup leaves
its cardinality unchanged.
\end{proof}

\subsection*{Finite groups and stationary products}

For $G$ finite, $A={\mathbb{R}}$ with trivial action and $n=7$, suspension,
Morita equivalence and periodicity give 
\begin{equation*}
H\cong\func{KKO}_0^G({\mathbb{R}},{\mathbb{R}})\cong R. 
\end{equation*}
Recall the index description of the second identification. Compress to the
range of the represented scalar unit: the off-diagonal terms are compact by
the commutator condition and the complementary representation is zero.
Average over $G$ and take the self-adjoint part. These compact changes are
straight-line cycle homotopies. The resulting odd operator has a Fredholm
component from the even space to the odd space, with equivariant index the
difference of its kernel and cokernel. On their orthogonal complements the
polar isometry differs from the component by a compact operator, since its
modulus is the identity modulo compacts there. The isometry gives a
degenerate cycle. Thus finite representations in the two parities generate,
and the index takes these generators to their formal difference.

For clarity, the index is homotopy invariant also for a module over the
interval. Near any parameter choose finitely many sections in the odd module
spanning the cokernel at that point and add a finite free even summand
mapping to them. Use all their translates, with the corresponding
permutation action on the summand. The enlarged map $T$ is onto nearby: $TT^*
$ is identity modulo compacts and invertible at the point. A continuous
function supported near zero, equal to one on a smaller neighborhood of zero
and vanishing at one, applied to $TT^*$ is compact and has norm less than
one nearby. Here norms of compact module operators vary continuously, first
for finite sums of rank ones by their finite Gram matrices, then by
approximation. The projection $1-T^*(TT^*)^{-1}T$ is compact on a smaller
closed interval. Its range is a finite projective module (approximate the
projection within one by a finite-rank map and invert the compression). Its
fibers have locally constant representation type: average a local
trivialization over the finite group to obtain intertwiners that remain
invertible near the chosen point. Subtraction of the added summand recovers
the original index by the kernel--cokernel sequence. This proves local
constancy and hence invariance. Tensoring finite cycles gives the ring
product. In particular if $d$ is the number of irreducible real
representation types, the scalar defect for $m_j=2^j$ is $L^d$, where $L={%
\mathbb{Z}}_2/{\mathbb{Z}}$, with $R$ acting on $R\otimes_{\mathbb{Z}}L$ by
multiplication on the first factor. Indeed complete reducibility makes the
irreducible classes an integral basis.

\begin{proposition}
\label{stationary} Let $H$ be a finite-rank free abelian group and $T$ an
endomorphism. Choose $a$ so the ranks of $T^jH$ are constant for $j\ge a$,
and write $M=T^aH$. The defect for $T^jH$ is the cokernel of $%
M\to\varprojlim_k M/T^kM$. It vanishes if $|\det(T|_M)|=1$ and otherwise has
cardinality continuum. The identification respects every action commuting
with $T$.
\end{proposition}

\begin{proof}
Dropping the initial terms does not change the limit. Every residue system
has a fixed image in $H/M$; subtract a lift in $H$. The remaining residues
belong to $M/T^kM$, and an element of $H$ inducing such residues already
belongs to $M$. This proves the assertion by inclusion, without choosing a
splitting. The map $T$ is injective on $M$ by equality of rational ranks and
absence of torsion. Hence every successive index is $[M:TM]=|\det(T|_M)|$,
by integral diagonal reduction. The empty determinant is one. Index one
gives a stationary filtration; otherwise the binary branching argument above
applies to the finite quotients of $M$. All inclusions are equivariant for
the commuting action.
\end{proof}

For example, take every $V_j$ equal to the regular representation of a
finite nontrivial group of order $q$. Its class $\rho$ satisfies $%
x\rho=\dim(x)\rho$: on the summand indexed by $g$ in the regular tensor
product apply $g^{-1}$ to the other factor to remove its action. Thus $%
\rho^jR=q^{j-1}{\mathbb{Z}}\rho$. The integral lattice here is exactly ${%
\mathbb{Z}}\rho$, since dimension is onto and the trivial representation
occurs once in the regular representation. Proposition~\ref{stationary}
gives $\widehat{\mathbb{Z}}_q/{\mathbb{Z}}$, with action through dimension,
where $\widehat{\mathbb{Z}}_q=\varprojlim_k{\mathbb{Z}}/q^k{\mathbb{Z}}$.

\begin{example}
\label{sign} For $G=C_2$, write $s$ for the sign class. The positive and
negative eigenspaces of an orthogonal involution give $R={\mathbb{Z}}%
[s]/(s^2-1)$. Compare $\rho=1+s$ with the trivial representation of
dimension two. The pair $(1,\rho)$ is an integral basis, whereas $(1+s,1-s)$
spans a subgroup of index two. In the former basis the regular completion is 
\begin{equation*}
{\mathbb{Z}}\,1\oplus{\mathbb{Z}}_2\rho,  \qquad s(a+b\rho)=-a+(a+b)\rho. 
\end{equation*}
Indeed $\rho^2=2\rho$ and $\rho^jR=2^{j-1}{\mathbb{Z}}\rho$; reduction
leaves the first coordinate unchanged. Modulo $R$ this gives $L$ with $s$
acting trivially. For scalar two, reduction in the basis $(1,s)$ instead
gives $L^2$ with $s$ interchanging the coordinates. Consequently $s-1$ kills
the first module but not the second: apply it to $(x,0)$ with $0\ne x\in L$.
This is a distinction of $R$-modules, not a comparison of abstract abelian
group ranks.

For comparison, write $I=\ker(\dim:R\to{\mathbb{Z}})$ and $u=s-1$. All
complex irreducibles of $C_2$ are defined over the reals, so
complexification identifies the two representation rings here. In the
integral basis $(1,u)$ we have $I={\mathbb{Z}}u$, $u^2=-2u$ and $su=-u$.
Hence 
\begin{equation*}
I^j=2^{j-1}{\mathbb{Z}}u,\qquad  \varprojlim_j R/I^j={\mathbb{Z}}\,1\oplus{%
\mathbb{Z}}_2u. 
\end{equation*}
The cokernel of the completion map is again $L$, but $s$ now acts by $-1$.
This differs from the regular case since $1/3+{\mathbb{Z}}$ has order three
in $L$. In fact the annihilators of the two cokernels are $(s-1)$ in the
regular case and $(s+1)$ in the augmentation case: no nonzero integer kills $%
L$, which contains elements of every odd order. This last computation
compares filtrations only; $u$ is virtual and is not a multiplicity in
Theorem~\ref{realization}.
\end{example}

\subsection*{Classes invisible on finite source summands}

Return to $G$ trivial, $n=7$ and $m_j=2^j$. Let $A_i={\mathbb{R}}^i$ with
coordinate truncations. By finite additivity the source maps on groups are
extension by zero, so $H=\bigoplus_{k\ge1}{\mathbb{Z}}$. Write $\mathcal{D}$
for the resulting defect and put 
\begin{equation*}
c_0^{(2)}({\mathbb{Z}})=\{(a_k)\in\prod_k{\mathbb{Z}}:\text{ for each }j,  \
2^j\mid a_k\text{ for all but finitely many }k\}. 
\end{equation*}
The inclusion of the first $l$ summands is a strict map from the constant ${%
\mathbb{R}}^l$ to $A$, truncating or padding with zeros at each stage. Thus
its pullback acts on defects, even though a general compatible family need
not factor through a fixed source stage.

\begin{theorem}
\label{invisible} Restriction to the individual summands gives a short exact
sequence 
\begin{equation}  \label{detection}
0\longrightarrow c_0^{(2)}({\mathbb{Z}})/\bigoplus_k{\mathbb{Z}}
\longrightarrow\mathcal{D}\xrightarrow{\pi} \prod_k({\mathbb{Z}}_2/{\mathbb{Z%
}})\longrightarrow0.
\end{equation}
Its kernel consists precisely of classes invisible on every finite summand
and has cardinality continuum.
\end{theorem}

\begin{proof}
Coordinate reduction identifies the completion with 
\begin{equation*}
\{(z_k)\in\prod_k{\mathbb{Z}}_2:z_k\to0\text{ in the }2\text{-adic topology}%
\}. 
\end{equation*}
Indeed a compatible family defines a $2$-adic integer in each coordinate,
and finite support at level $j$ says all but finitely many coordinates
vanish modulo $2^j$. Conversely these finite-support reductions reconstruct
the family. By \eqref{completion} we divide this subgroup by the
finite-support integers. Restriction now reduces each coordinate modulo ${%
\mathbb{Z}}$, giving the indicated kernel. Finite additivity identifies
restriction to any finite set with the corresponding tuple of coordinate
restrictions.

For surjectivity start with arbitrary representatives $y_k\in{\mathbb{Z}}_2$%
. Choose an integer $b_k$ representing $y_k$ modulo $2^k$. Then $z_k=y_k-b_k$
tends to zero and represents the prescribed coordinate classes. The
correction need not have finite support: it is made before forming a class
in the middle term, not as a change of representative there. Finally each
binary sequence $(e_k)$ yields $(2^ke_k)$ in the kernel before passage to
the quotient. Two such sequences give the same class exactly when they
differ at finitely many indices. Each equivalence class is countable, and
the whole product of integers has cardinality continuum. This proves both
bounds.
\end{proof}

All three terms of \eqref{detection} admit coordinate permutations and
restriction to subsets of the index set, with the corresponding groups on
the subset as targets. The maps commute with these operations by the
coordinate description. Can one choose the lifts additively? The answer is
already determined by the elements of order three.

\begin{proposition}
\label{torsion} Put $L={\mathbb{Z}}_2/{\mathbb{Z}}$ and write $%
B[q]=\ker(q:B\to B)$ for an abelian group $B$. For every odd integer $q>1$,
the map on $q$-torsion induced by $\pi$ in \eqref{detection} identifies with
the inclusion 
\begin{equation*}
\bigoplus_{k\ge1}{\mathbb{Z}}/q{\mathbb{Z}}  \longrightarrow\prod_{k\ge1}{%
\mathbb{Z}}/q{\mathbb{Z}}. 
\end{equation*}
In particular, \eqref{detection} does not split even as a sequence of
abelian groups. Every lift of a family with infinitely many nonzero
coordinates has infinite order.
\end{proposition}

\begin{proof}
Write $H=\bigoplus_k{\mathbb{Z}}$ and represent a class in $\mathcal{D}$ by
a sequence $z$ of $2$-adic integers tending to zero. If a nonzero integer $b$
kills the class, then $bz\in H$. Outside the finite support of $bz$ we have $%
z_k=0$ because ${\mathbb{Z}}_2$ is torsion-free. In particular, the image of
any torsion class has finite support.

Now $q$ is a unit in ${\mathbb{Z}}_2$. Division by $q$ therefore defines
isomorphisms 
\begin{equation*}
H/qH\longrightarrow\mathcal{D}[q],\quad a+qH\longmapsto a/q+H,  \qquad {%
\mathbb{Z}}/q{\mathbb{Z}}\longrightarrow L[q],\quad  b+q{\mathbb{Z}}%
\longmapsto b/q+{\mathbb{Z}}. 
\end{equation*}
Indeed, in each case the numerator of a class killed by $q$ is recovered by
multiplying a representative by $q$, and changing the representative changes
the numerator by a multiple of $q$. Taking coordinates gives the asserted
inclusion since taking $q$-torsion commutes with products. A section of $\pi$
would restrict to a right inverse of this proper inclusion, which is
impossible.
\end{proof}

For instance, the constant family $1/3+{\mathbb{Z}}$ has order three in $%
\prod_k L$. It lifts by Theorem~\ref{invisible}, but every lift has infinite
order. Its triple is a nonzero class invisible on every finite summand.

\section{Real and complex classes}

\label{comparison} For a real algebra $D$ write $D_{\mathbb{C}}=D+iD$,
represented on the complexified Hilbert space. Conjugation $\tau$ commutes
with the extended action. Conversely a conjugate-linear involutive $*$%
-automorphism on a complex algebra gives this form with real part the fixed
algebra: the two coordinates of $z$ are $(z+\tau z)/2$ and $(z-\tau z)/(2i)$%
. The coordinate projections are contractive, so the decomposition is
topological. Applied stagewise it gives exactness of complexification and
identifies compatible complex families with pairs of compatible real
families. In particular the real form is extra structure, not a choice
inferred from the complex algebra alone.

Write $P_n^{\mathbb{C}}$ for \eqref{formula} using complex equivariant
Kasparov groups on $A_{\mathbb{C}},B_{\mathbb{C}}$. Complexifying a cycle
gives a natural map $c:P_n(A,B)\to P_n^{\mathbb{C}}$. Indeed the rank-one
operators extend to rank-one operators, and the module relations and
homotopies extend by linearity. Complexification identifies the interior
tensor products by the map on elementary real tensors, which preserves inner
products and has dense complex span. The connection conditions extend by
linearity and the product positivity condition modulo compacts persists:
positivity of a real operator in the quotient is preserved by the induced $*$%
-homomorphism, and the Kasparov positivity test with left factors follows by
the approximate identity argument below.

More explicitly, for the self-adjoint product test operator $T$ modulo
compacts, suppose $aTa^*\ge0$ for every real represented $a$. Taking a
positive contractive approximate identity $e_\nu$ of the source yields $%
e_\nu T e_\nu\ge0$. For a complex represented $z$, the elements $z(e_\nu T
e_\nu)z^*$ are positive and converge in norm to $zTz^*$ since $ze_\nu\to z$.
Thus complexified product cycles are product cycles. Proposition~\ref%
{product} now gives multiplicativity on towers.

\subsection*{Restriction of scalars}

In degree $n$ use suspension models throughout, taking a common nonnegative
representative modulo eight. Conjugation $\kappa$ sends a complex cycle to
the one on $\overline E$ with 
\begin{equation*}
\bar x b=\overline{x\tau(b)},\quad  \langle\bar x,\bar y\rangle=\tau\langle
x,y\rangle,\quad  \bar\phi(a)\bar x=\overline{\phi(\tau(a))x}. 
\end{equation*}
The operator and group action are transported by $x\mapsto\bar x$. This
preserves rank-one operators and homotopies; applying it twice gives the
original cycle. Here $\tau$ acts pointwise on suspended coefficients. In
particular the involution is taken in the stated degree, not transported
without a sign through a two-degree Bott shift.

\begin{theorem}
\label{fixed} For every $G$ under consideration there is a natural additive
map $r:P_n^{\mathbb{C}}\to P_n(A,B)$ satisfying 
\begin{equation*}
rc=2,\qquad cr=1+\kappa,\qquad \kappa c=c. 
\end{equation*}
In particular both $\ker c$ and $(P_n^{\mathbb{C}})^\kappa/cP_n(A,B)$ are
annihilated by two. Consequently $c$ induces an isomorphism 
\begin{equation*}
P_n(A,B)[1/2]\xrightarrow{\ \cong\ }  \big(P_n^{\mathbb{C}}[1/2]\big)%
^{\kappa} 
\end{equation*}
where the inverse sends a fixed element $x$ to $r(x)/2$.
\end{theorem}

\begin{proof}
We give the module calculation to specify the normalization; compare \cite[%
Section 3.1, Lemma 3]{Guerin} and \cite[Definition 3.8]{Schick}. Write $D$
for a suspended real target stage. Restrict the source representation to the
real algebra and give $E$ the real $D$-valued inner product 
\begin{equation*}
(x,y)_r=\func{Re}\langle x,y\rangle,  \qquad \func{Re}b=(b+\tau b)/2. 
\end{equation*}
For $b=\langle x,x\rangle$ we have $0\le b\le 2\func{Re}b$ and $\|\func{Re}%
b\|\le\|b\|$, proving definiteness and completeness. Adjoin $i$ times each
generator to a countable generating set. Complex adjointable operators
retain their adjoints, and a complex rank-one operator becomes 
\begin{equation*}
\theta^{{\mathbb{C}}}_{x,y}=\theta^r_{x,y}+\theta^r_{ix,iy}, 
\end{equation*}
by separating the two real coordinates of $\langle y,z\rangle$. Thus all
compactness tests survive restriction. The equivalent norms preserve
continuity, and the construction works over the homotopy interval and
respects direct sums.

For a real target map $D\to D^{\prime }$ the canonical map from $%
E_r\otimes_D D^{\prime }$ to $(E\otimes_{D_{\mathbb{C}}}D^{\prime }_{\mathbb{%
C}})_r$ sends $x\otimes d^{\prime }$ to the same tensor. Inner products
agree because taking real parts commutes with the coefficient map and with
multiplication by real coefficients on both sides. The range is dense since
an imaginary scalar in the second factor moves to the first. This proves
target naturality; source naturality is restriction of representations.
Equivalently, with $a+ib$ acting on $D^2$ by the matrix with rows $(a,-b)$
and $(b,a)$, the map 
\begin{equation*}
E\otimes_{D_{\mathbb{C}}}D^2\to E_r,\qquad x\otimes(u,v)\mapsto xu+ixv 
\end{equation*}
is balanced by matrix multiplication. Expanding the real inner product gives
precisely the matrix inner product on tensors, and a real approximate
identity gives dense range. This identifies the map with matrix
realification followed by Morita equivalence.

On complexifying a real cycle and restricting again, its real and imaginary
coordinates are orthogonal copies of the original cycle. Conjugation of the
complexification is unitarily identified with it by the original real
structure. In the other order the map 
\begin{equation*}
(E_r)_{\mathbb{C}}\longrightarrow E\oplus\overline E,\qquad  x\otimes
z\longmapsto 2^{-1/2}(zx,z\bar x) 
\end{equation*}
preserves inner products: on real generators the two summands average the
original inner product and its conjugate. The images of $x$ and $ix$
separate the two summands by complex linear combinations. The map
intertwines the real source, hence its complex span, as well as the grading,
operator and action. These three identifications prove the identities at
each stage. Naturality carries them through both limits. Integrally, $rc$
kills $\ker c$ and $2x=crx$ for fixed $x$. After localization $rc=2$ gives
injectivity, and $cr=1+\kappa$ gives the indicated inverse on fixed
elements. This argument localizes only the finished groups.
\end{proof}

\begin{proposition}
\label{two} For finite $G$ there is a natural complex 
\begin{equation*}
\cdots\to P_{n-1}(A,B)\xrightarrow{\eta}P_n(A,B)  \xrightarrow{c}P_n^{%
\mathbb{C}}\xrightarrow{\delta}P_{n-2}(A,B)  \xrightarrow{\eta}%
P_{n-1}(A,B)\to\cdots . 
\end{equation*}
Each homology group is killed by two. The sequence is exact after inverting
two, and integrally if the post-colimit kernel towers of all the arrows are
Mittag--Leffler.
\end{proposition}

\begin{proof}
Use Schick \cite[Theorem 2.16]{Schick} for the discrete group $G$.
Finiteness makes the given topology discrete, and separability implies $%
\sigma$-unitality at every stage. Here $\eta$ is multiplication by the real
scalar Hopf class with trivial $G$-action, and $2\eta=0$. More precisely,
the scalar maps are tensored externally with the identity, as in the proof
of \cite[Theorem 2.16]{Schick}. We need no assertion that the entire
equivariant degree-one coefficient group is cyclic. The map $\delta$ is
inverse complex Bott periodicity followed by forgetting complex structure.
Take the source colimit first, so the resulting sequences at each target are
exact. Theorem~\ref{defect} proves the last integral assertion.

For any incoming arrow $f:U\to V$ of these rows with kernel $K$, if $2K=0$
then ${\varprojlim{}^1} K$ is killed by two. If instead $2f=0$,
multiplication by two factors as $U\to K\hookrightarrow U$. On $K$ the
reverse composite is also multiplication by two. Thus $\ker({\varprojlim{}^1}
K\to{\varprojlim{}^1} U)$ is killed by two as well. The first case applies
to $c$ since $\ker c={\func{im}}\eta$; the second applies to $\eta$.

For $\delta$ the needed factorization is different. Write $V$ for its real
codomain. Since ${\func{im}}\delta=\ker\eta$, the map $2:V\to V$ has image
in ${\func{im}}\delta$. Moreover it lifts naturally through $\delta$:
complexify and then apply complex Bott periodicity in the direction inverse
to the shift in $\delta$. Forgetting after complexification gives twice the
real class, by Theorem~\ref{fixed} and its matrix identification. Hence
twice every compatible element of $\ker\eta$ has compatible lifts. This
proves the remaining bound. Localization is exact on abelian groups, so
localization of the already formed complex has zero homology. No commutation
of localization with an infinite product is used.
\end{proof}

\subsection*{Sharpness in the comparison complex}

Use the following ordinary coefficients, in order from degree zero to degree
seven: 
\begin{equation*}
KO_*({\mathbb{R}}):\quad {\mathbb{Z}},\ {\mathbb{Z}}/2,\ {\mathbb{Z}}/2,\ 0,
\ {\mathbb{Z}},\ 0,\ 0,\ 0. 
\end{equation*}
The complex coefficients are ${\mathbb{Z}}$ in even degrees and zero in odd
degrees. See \cite[Theorem 1.4.7 and the following remarks and table,
pp.~22--23]{Schroeder}; the class $\eta$ generates $KO_1$. In particular $%
\eta:KO_0\to KO_1$ is reduction modulo two.

\begin{theorem}
\label{sharp} For every integer $m>1$ there is a surjective tower $B(m)$ of
separable real algebras such that, for trivial $G$ and constant source ${%
\mathbb{R}}$, 
\begin{equation*}
\frac{\ker(c:P_1\to P_1^{\mathbb{C}})} {\func{im}(\eta:P_0\to P_1)}  \cong%
\begin{cases}
{\mathbb{Z}}/2, & m\text{ odd}, \\ 
0, & m\text{ even}.%
\end{cases}
\end{equation*}
Thus the exponent bound of Proposition~\ref{two} is attained even for $m=3$.
\end{theorem}

\begin{proof}
Start with the constant list of real compact operator algebras $D$ and
arrows $\lambda_{{\mathbb{R}}^m}$ from Lemma~\ref{amplify}. Apply Lemma~\ref%
{paths} to $0\to0\to D\xrightarrow{1}D\to0$ with these arrows and take the
replaced quotient column. Its comparison diagram on groups is isomorphic to
the original one: the horizontal homotopy equivalences complexify to
homotopy equivalences, and both $\eta$ and $c$ are natural. Under stability
the relevant rows are 
\begin{equation*}
{\mathbb{Z}}\xrightarrow{\bmod 2}{\mathbb Z}/2\longrightarrow0 
\end{equation*}
with bonding maps multiplication by $m$. The first limit vanishes because
every coordinate must be divisible by all powers of $m$. The second is ${%
\mathbb{Z}}/2$ for odd $m$ and zero for even $m$; the complex limit is zero
in either case. For odd $m$ the family of nonzero residues has an odd
integral lift at every stage but no compatible lift. Taking every lift equal
to one gives the obstruction $(1-m)_j$ in the derived limit of the kernel
tower $2{\mathbb{Z}}$ with arrows $m$. It is nonzero by the lifting
criterion and its double is the image of the constant family of twos under $%
d_{2{\mathbb{Z}}}$.
\end{proof}

The argument also gives a criterion for nonstationary multiplicities $m_j\ge1
$. If infinitely many are even, every coordinate in the residue limit is
zero. If only finitely many are even, pass to the odd tail. There the
residue limit is ${\mathbb{Z}}/2$, while the integral limit is zero
precisely when infinitely many factors exceed one: the partial products from
each starting index are then unbounded. Otherwise the tail is constant with
identity maps and reduction is onto. Hence the homology is nonzero exactly
when there are finitely many even factors and infinitely many nonunit
factors. This criterion concerns the displayed degree alone.

For $m=3$ the obstruction can also be read directly from the lifting
equations. A lift of the nonzero residue family would consist of odd
integers $a_j$ satisfying $a_j=3a_{j+1}$. In particular, $a_1$ would be
divisible by $3^k$ for every $k$, forcing $a_1=0$. Thus reduction modulo two
is onto at every stage but not on compatible families. The failure of
exactness occurs between $\eta$ and $c$ in the ordinary inverse limit.

\section{Finite restrictions and row-finite products}

Theorem~\ref{invisible} distinguishes two conditions on the support of a
lift. Each stage may involve only finitely many source coordinates, yet no
single finite set of coordinates need suffice for all stages. For towers of
finite sets, one can see the distinction directly in a matrix. Let $%
X=\bigcup_i X_i$ and $Y=\bigcup_jY_j$ be increasing exhaustions by finite
discrete sets with trivial actions. Put $R_X=(C(X_i,{\mathbb{R}}))_i$ and
similarly for $Y$. The bonding maps are restrictions along inclusions.
Pullback along a surjection of finite spaces would instead be an injection
in the opposite direction.

\begin{proposition}
With $L_n={\func{KKO}}_n^G({\mathbb{R}},{\mathbb{R}})$ one has 
\begin{equation*}
P_n(R_X,R_Y)\cong\prod_{y\in Y}\bigoplus_{x\in X}L_n. 
\end{equation*}
If $u$ and $v$ are composable homogeneous matrices in this order, their
product has entries $\sum_y u_{yx}\otimes_{\mathbb{R}} v_{zy}$ in row $z$,
column $x$.
\end{proposition}

\begin{proof}
At finite stages insert the inclusion of summand $x$ before a class and the
projection onto $y$ after it. The biproduct identities recover the class by
summing its entries with the reverse projections and inclusions. Source
pullback pads columns with zeros; target pushforward deletes rows. At fixed $%
j$ each of the finitely many rows can be prescribed with finite support,
since the union of those supports lies in a single $X_i$. Passing to
compatible row restrictions gives the stated product with no uniform bound
on the supports. For each $z$ only finitely many $y$ occur in $v$, and the
corresponding rows of $u$ have finite union of supports. At these finite
stages insert the sum of the middle coordinate idempotents into the Kasparov
product. This gives the formula, with the factors in the indicated order.
\end{proof}

For trivial $G$ the identity matrix in degree zero on an infinite $X$
illustrates the absence of a common finite source stage. Replacing its
diagonal entries by the nonzero element of $KO_1({\mathbb{R}})={\mathbb{Z}}/2
$ gives a nonzero class whose complexification vanishes since $K_1({\mathbb{C%
}})=0$. In degree four, complexification on coefficients has image $2{%
\mathbb{Z}}$ in $K_4({\mathbb{C}})={\mathbb{Z}}$: in the comparison sequence
the next map onto $KO_2({\mathbb{R}})={\mathbb{Z}}/2$ is surjective because $%
KO_3({\mathbb{R}})=0$. Conjugation fixes the whole degree-four complex group
since it negates the degree-two Bott generator and hence fixes its square.
Thus even a single entry distinguishes the complexification image from the
fixed subgroup. For these restriction towers the post-colimit kernels in
Proposition~\ref{two} have onto row restrictions by zero extension, so the
comparison sequence itself is exact integrally.

Thus the two integral bounds in Theorem~\ref{fixed} are also sharp, even
with zero homology in Proposition~\ref{two}. In contrast, Theorem~\ref{sharp}
requires failure of compatible lifting, not just a nonzero kernel at a stage.

\section*{Acknowledgments}

\noindent \textit{Use of generative AI.} Artificial intelligence tool
(GPT-6.3 Astra) was used to assist with the literature search and to refine
the grammar and phrasing of this manuscript. The author have thoroughly
reviewed all content and assume full responsibility for the final text.


\begin{thebibliography}{99}
\bibitem{AK} Y. Arano and Y. Kubota, `A categorical perspective on the
Atiyah--Segal completion theorem in $KK$-theory', \textit{J. Noncommut. Geom.%
} \textbf{12} (2018), no. 2, 779--821. doi:10.4171/JNCG/291.

\bibitem{BJM} I. Barnea, M. Joachim and S. Mahanta, `Model structure on
projective systems of $C^*$-algebras and bivariant homology theories', 
\textit{New York J. Math.} \textbf{23} (2017), 383--439.

\bibitem{Blackadar} B. Blackadar, \textit{K-Theory for Operator Algebras},
2nd ed., Mathematical Sciences Research Institute Publications 5, Cambridge
University Press, Cambridge, 1998.

\bibitem{Bonkat} A. Bonkat, Bivariante K-Theorie f\"ur Kategorien
projektiver Systeme von $C^*$-Algebren, Inaugural-Dissertation,
Westf\"alische Wilhelms-Universit\"at M\"unster, 2002.

\bibitem{Folland} G. B. Folland, \textit{A Course in Abstract Harmonic
Analysis}, 2nd ed., CRC Press, Boca Raton, FL, 2016.

\bibitem{Fragoulopoulou} M. Fragoulopoulou, \textit{Topological Algebras
with Involution}, North-Holland Mathematics Studies 200, Elsevier,
Amsterdam, 2005.

\bibitem{Guerin} S. Gu\'erin, `Exact sequence between real and complex
bivariant $K$ theories and application to the $\mathbb{Z}_2$ pairing',
arXiv:1907.07138v1 (2019).

\bibitem{K80} G. G. Kasparov, `The operator $K$-functor and extensions of $%
C^*$-algebras' (in Russian), \textit{Izv. Akad. Nauk SSSR Ser. Mat.} \textbf{%
44} (1980), 571--636, 719.

\bibitem{Kasparov} G. G. Kasparov, `Equivariant $KK$-theory and the Novikov
conjecture', \textit{Invent. Math.} \textbf{91} (1988), 147--201.

\bibitem{KatzFriedman} A. A. Katz and O. Friedman, `On projective limits of
real $C^*$- and Jordan operator algebras', \textit{Vladikavkaz. Mat. Zh.} 
\textbf{8} (2006), no. 2, 33--38.

\bibitem{Phillips} N. C. Phillips, `Representable $K$-theory for $\sigma$-$%
C^*$-algebras', \textit{K-Theory} \textbf{3} (1989), 441--478.

\bibitem{Schick} T. Schick, `Real versus complex $K$-theory using Kasparov's
bivariant $KK$-theory', \textit{Algebr. Geom. Topol.} \textbf{4} (2004),
333--346.

\bibitem{Schochet} C. Schochet, `Equivariant $KK$-theory for inverse limits
of $G$-$C^*$-algebras', \textit{J. Austral. Math. Soc. Ser. A} \textbf{56}
(1994), 183--211. doi:10.1017/S1446788700034832.

\bibitem{Schroeder} H. Schr\"oder, \textit{K-Theory for Real $C^*$-Algebras
and Applications}, Pitman Research Notes in Mathematics Series 290, Longman
Scientific \& Technical, Harlow, 1993.

\bibitem{Weibel} C. A. Weibel, \textit{An Introduction to Homological Algebra%
}, Cambridge Studies in Advanced Mathematics 38, Cambridge University Press,
Cambridge, 1994.

\bibitem{WI} J. Weidner, `$KK$-groups for generalized operator algebras. I', 
\textit{K-Theory} \textbf{3} (1989), 57--77.

\bibitem{WII} J. Weidner, `$KK$-groups for generalized operator algebras.
II', \textit{K-Theory} \textbf{3} (1989), 79--98.
\end{thebibliography}
\end{document}